\documentclass[11pt,a4paper]{article}
\usepackage[margin=2.35cm,headheight=14pt]{geometry}
\usepackage[T1]{fontenc}
\usepackage{lmodern}
\usepackage{amsmath,amssymb,amsthm,mathtools,mathrsfs,booktabs}
\usepackage[dvipsnames]{xcolor}
\usepackage{microtype,hyperref}
\hypersetup{colorlinks=true,linkcolor=MidnightBlue,citecolor=MidnightBlue,
 urlcolor=MidnightBlue,pdftitle={Negative Principal Minors of Bivariate Bernstein--Bezier Collocation Matrices}}
\newtheorem{theorem}{Theorem}[section]
\newtheorem{lemma}[theorem]{Lemma}
\newtheorem{proposition}[theorem]{Proposition}
\newtheorem{corollary}[theorem]{Corollary}
\theoremstyle{remark}

\newcommand{\I}{\mathcal I}
\newcommand{\One}{\boldsymbol 1}

\title{\bfseries Negative Principal Minors of Bivariate\\
Bernstein--B\'ezier Collocation Matrices}
\author{Xinyu Wu \and Jiansong Deng}
\date{}
\begin{document}
\maketitle

\begin{abstract}
We exhibit a negative principal minor of order $758$ in the
degree-$41$ bivariate Bernstein--B\'ezier collocation matrix,
disproving the strong form of Schumaker's conjecture on principal-minor
positivity. Jacobi's complementary minor identity and a reflection
symmetry reduce the sign calculation to two integer determinants of
order $11$ with opposite signs.
The same index set also gives a counterexample to Floater's more
general monomial-power positivity conjecture. The boundary block
decomposition shows that adjoining an arbitrary subset of boundary
indices preserves negativity.
\end{abstract}
\noindent\textbf{Keywords.} Bernstein--B\'ezier collocation;
Schumaker's conjecture; principal minors; constrained interpolation;
$P$-matrices

\section{Introduction}
The Bernstein--B\'ezier representation relates polynomial interpolation
on a triangle to the determination of its Bernstein coefficients.
Evaluation at the complete barycentric grid is a well-posed
interpolation problem. In the construction of spline macro-elements,
however, some coefficients have already been prescribed and the
remaining coefficients must be recovered from values at the matching
domain points. This partial interpolation problem, described in
Lai and Schumaker \cite[Section~2.9]{LaiSchumaker2007}, is governed
by a principal submatrix of the full collocation matrix. For a fixed
set of free coefficients, unique solvability for arbitrary point-value
data is equivalent to nonsingularity of the corresponding principal
submatrix.

In 2003, Schumaker conjectured that every such principal submatrix is
nonsingular \cite{Schumaker2022}. The discussion following the formal
statement in Lai and Schumaker \cite[Conjecture~2.22, p.~36]{LaiSchumaker2007}
records the stronger conjecture that all corresponding principal minors
are positive. In the notation of Section~\ref{sec:main}, the two
assertions are
\begin{equation}\label{eq:claims}
\begin{aligned}
\mathrm{(N)}&\quad \det M_d[\Lambda,\Lambda]\ne0,\\
\mathrm{(P)}&\quad \det M_d[\Lambda,\Lambda]>0,
\end{aligned}
\end{equation}
for every degree and every nonempty set of matching indices.
Assertion (N) is precisely the uniqueness requirement for constrained
interpolation. Assertion (P) says that the full matrix is a
$P$-matrix. We study assertion (P).

There is a natural one-dimensional precedent for positivity.
Univariate Bernstein collocation matrices at strictly increasing
nodes in $(0,1)$ are strictly totally positive
\cite{MarcoMartinez2013}; see also \cite{Pinkus2010} for the
general theory. Consequently, their square submatrices have positive
determinants when the row and column orders are respected. On a
triangular grid, the blocks associated with individual edges are
univariate Bernstein collocation matrices. Assertion (P) asks whether
principal minors indexed by arbitrary interior grid points are also
positive.

Jakli\v{c} and Kandu\v{c} \cite[Theorem~2]{JaklicKanduc2014}
proved (P) for all index subsets when $d\leq17$. Their results
also cover several configurations at arbitrary degree, including
boundary subsets and subsets on a line with one fixed barycentric
coordinate. Their approach uses positive definiteness of a symmetric
part as a sufficient condition, together with the boundary block
decomposition.
Foucart \cite[p.~1154]{Foucart2015} distinguished the weak and
strong forms and gave reformulations involving mixed polynomial
bases and bivariate Vandermonde matrices. Floater \cite{Floater2023}
reported that Foucart had established (P) for $d\leq20$.
Foucart's preprint \cite[Section~3]{Foucart2026} provides an argument
for this result and establishes (P) for additional classes of index sets.

A different direction is to fix the order of the minor and allow
the degree to vary. Floater \cite[Theorem~1]{Floater2023} proved
positivity of every principal minor of order at most three for
arbitrary degree. He also proposed the monomial-power positivity
conjecture \cite[Conjecture~3]{Floater2023}. For any finite nonempty set
$X\subset[1,\infty)^s$, it asserts that the matrix
$A_X=[x^y]_{x,y\in X}$ has positive determinant, where
$x^y=\prod_{i=1}^s x_i^{y_i}$. Floater proved this for $|X|\leq3$ in
every dimension. More recently, Floater developed
determinant bounds for one-dimensional exponential kernels
\cite{Floater2026}, motivated in part by the Hadamard-product
formulation of this problem.

The present paper gives an explicit counterexample to (P) with the
help of AI (ChatGPT 6). At
degree $41$, we specify $758$ strictly interior indices whose
principal determinant is negative. Jacobi's complementary minor
identity and a reflection symmetry reduce the sign calculation to two
explicitly defined integer determinants of order $11$. For the set
$X\subset[1,\infty)^3$ of retained indices, the Bernstein principal
submatrix is obtained from $A_X$ by multiplying its columns by positive
factors. Hence $\det A_X<0$, and the same example refutes Floater's
monomial-power positivity conjecture.

The known boundary decomposition
\cite{JaklicKanduc2014,Floater2023} gives a further consequence:
adjoining any subset of the $123$ boundary indices to this fixed
interior set preserves the negative sign. In particular, adjoining
the whole boundary gives an order-$881$ negative principal minor.
The results are stated in Section~\ref{sec:main} and proved in
Section~\ref{sec:proof}.

\section{The matrix and the counterexample}\label{sec:main}
For $d\geq1$, set
\[
\I_d=\{\alpha\in\mathbb Z_{\geq0}^3:|\alpha|=d\},\qquad
\partial\I_d=\{\alpha\in\I_d:\alpha_1\alpha_2\alpha_3=0\}.
\]
We also set $\I_0=\{(0,0,0)\}$.
The degree-$d$ Bernstein basis on $x_1+x_2+x_3=1$ is
$B^{(d)}_\beta(x)=d!x^\beta/\beta!$, where
$\beta!=\beta_1!\beta_2!\beta_3!$. Its standard collocation matrix is
\begin{equation}\label{eq:M}
M_d(\alpha,\beta)=B^{(d)}_\beta(\alpha/d)
=\frac{d!}{d^d\beta!}\prod_{i=1}^3\alpha_i^{\beta_i},
\qquad \alpha,\beta\in\I_d,
\end{equation}
with $0^0=1$. Rows and columns of a principal submatrix are indexed
in the same order. Simultaneous reordering leaves its determinant
unchanged. A real matrix is a $P$-matrix when all its nonempty
principal minors are strictly positive.

Define
\begin{align}
L_*&=\{1,2,3,4,5,6,9,10,11,12,13\},\label{eq:L}\\
\mathcal H&=\{(\ell+1,39-\ell,1),\ (1,39-\ell,\ell+1):
                   \ell\in L_*\},\label{eq:holes}\\
\Lambda^\circ&=(\I_{41}\setminus\partial\I_{41})\setminus\mathcal H.
\label{eq:retained}
\end{align}
All $22$ indices in $\mathcal H$ are distinct and strictly interior.
There are $903$ indices in $\I_{41}$, of which $123$ are on the
boundary and $780$ are strictly interior. Hence $|\Lambda^\circ|=758$.

\begin{theorem}\label{thm:interior}
The matrix $M_{41}$ is not a $P$-matrix. In fact,
\[
\boxed{\det M_{41}[\Lambda^\circ,\Lambda^\circ]<0.}
\]
\end{theorem}

\begin{corollary}[Arbitrary boundary extensions]\label{cor:any}
For every subset $S\subseteq\partial\I_{41}$,
\begin{equation}\label{eq:any}
\boxed{\det M_{41}[\Lambda^\circ\cup S,\Lambda^\circ\cup S]<0.}
\end{equation}
In particular, adding the whole boundary gives
a negative principal minor of order $881$.
\end{corollary}

\begin{corollary}[Monomial-power formulation]\label{cor:power}
Let $X=\Lambda^\circ\subset[1,\infty)^3$, and for positive vectors put
$x^y=\prod_{i=1}^3x_i^{y_i}$. Then
\[
\det A_X<0,\qquad A_X=[x^y]_{x,y\in X}.
\]
Consequently, Conjecture~3 of \cite{Floater2023} is false.
\end{corollary}

\section{Proof of the counterexample and its boundary extensions}\label{sec:proof}
\paragraph{Positive factors and a complementary minor.}
For $d\geq3$, put $m=d-3$, $\One=(1,1,1)$, and
\[
Q_m(a,b)=(a+\One)^b,\qquad a,b\in\I_m.
\]
For interior indices, substitution in \eqref{eq:M} gives
\begin{equation}\label{eq:scale}
M_d(a+\One,b+\One)=
\left(\prod_i(a_i+1)\right)Q_m(a,b)
\frac{d!}{d^d\prod_i(b_i+1)!}.
\end{equation}
The row and column factors are strictly positive. Moreover,
\begin{equation}\label{eq:Qdet}
\det Q_m=d^{\binom{m+2}{3}}
             \prod_{\substack{p,q\geq0\\p+q\leq m}}p!q!>0.
\end{equation}
Identify $\I_m$ with
$J_m=\{(i,j)\in\mathbb Z_{\geq0}^2:i+j\leq m\}$ by
$(i,j)\mapsto(i,j,m-i-j)$. Order both row and column labels by
increasing total degree, and then by increasing first coordinate.
Set $u=X_1/d$, $v=X_2/d$ on $X_1+X_2+X_3=d$.
After extracting $d^m$ from each column, $Q_m$ is the evaluation
matrix of $F_{ij}(u,v)=u^iv^j(1-u-v)^{m-i-j}$ at the nodes
$((p+1)/d,(q+1)/d)$, with $(i,j),(p,q)\in J_m$.
Each $F_{ij}$ equals $u^iv^j$ plus terms of strictly higher total
degree. Taking coefficient vectors as columns, the resulting
coefficient matrix in the ordered ordinary monomial basis is unit lower triangular.
The Newton polynomials
\[
N_{ij}(u,v)=\prod_{h=1}^i(u-h/d)\prod_{h=1}^j(v-h/d)
\]
equal $u^iv^j$ plus terms of strictly lower total degree, so their
coefficient matrix is unit upper triangular. Both basis changes
therefore have determinant $1$.

At the node labelled $(p,q)$, $N_{ij}$ vanishes whenever $p<i$ or
$q<j$. This holds for every entry above the diagonal, including
distinct labels of equal total degree. The Newton evaluation matrix
is thus lower triangular, with diagonal $i!j!/d^{i+j}$. Consequently,
\[
\begin{aligned}
\det Q_m&=d^{\sum_{(i,j)\in J_m}(m-i-j)}
             \prod_{(i,j)\in J_m}i!j!,\\
\sum_{(i,j)\in J_m}(m-i-j)
&=\sum_{k=0}^m(k+1)(m-k)=\binom{m+2}{3},
\end{aligned}
\]
which proves \eqref{eq:Qdet}.

For $a\in\I_m$, write $X=X_1+X_2+X_3$ and define
\begin{equation}\label{eq:Lagrange}
\mathscr L_a(X_1,X_2,X_3)
=\prod_{i=1}^3\prod_{j=1}^{a_i}(dX_i-jX),\qquad
\mathsf C_{b,a}=[X_1^{b_1}X_2^{b_2}X_3^{b_3}]\mathscr L_a.
\end{equation}
At the node $X_i=c_i+1$, with $c\in\I_m$, one has
$X=\sum_i(c_i+1)=m+3=d$. If $a\ne c$, equality of their
coordinate sums implies $a_i>c_i$ for some $i$, and the factor
with $j=c_i+1$ vanishes. At $c=a$,
\[
\mathscr L_a(a+\One)
=\prod_{i=1}^3\prod_{j=1}^{a_i}d(a_i+1-j)=d^m a!.
\]
Thus $(Q_m\mathsf C)_{c,a}=\mathscr L_a(c+\One)
=\delta_{ca}d^m a!$, so
\[
Q_m\mathsf C=D,\qquad D=\operatorname{diag}_{a\in\I_m}(d^m a!),
\qquad Q_m^{-1}=\mathsf C D^{-1}.
\]
For any $H\subseteq\I_m$, let $R=\I_m\setminus H$.
Jacobi's complementary principal-minor identity gives
\[
\det Q_m[R,R]
=\det Q_m\,\det(Q_m^{-1}[H,H])
=\frac{\det Q_m}{\prod_{h\in H}d^m h!}\det\mathsf C[H,H].
\]
The row and column factors in \eqref{eq:scale} combine as
\[
\prod_{a\in R}\left(\prod_i(a_i+1)\right)
             \frac{d!}{d^d\prod_i(a_i+1)!}
=\prod_{a\in R}\frac{d!}{d^d a!}.
\]
Therefore,
\begin{equation}\label{eq:certificate}
\boxed{
\det M_d[\One+R,\One+R]
=\underbrace{\left(\prod_{a\in R}\frac{d!}{d^d a!}\right)
\frac{\det Q_m}{\prod_{h\in H}d^m h!}}_{\displaystyle\kappa_{d,H}>0}
\det\mathsf C[H,H].}
\end{equation}
Thus the sign of the retained minor is determined by
$\det\mathsf C[H,H]$.

\paragraph{Reduction to two determinants of order $11$.}
Now take $m=38$, $d=41$, and
\[
B_\ell=(\ell,m-\ell,0),\qquad C_\ell=(0,m-\ell,\ell),
\qquad H=\{B_\ell,C_\ell:\ell\in L_*\}.
\]
Then $\mathcal H=\One+H$ and $\Lambda^\circ=\One+R$.
Let $\sigma(a_1,a_2,a_3)=(a_3,a_2,a_1)$. Formula
\eqref{eq:Lagrange} gives $\mathscr L_{\sigma a}(X_1,X_2,X_3)
=\mathscr L_a(X_3,X_2,X_1)$, and hence
$\mathsf C_{\sigma b,\sigma a}=\mathsf C_{b,a}$.
Since $\sigma B_\ell=C_\ell$, define
\[
G_{r\ell}=\mathsf C_{B_r,B_\ell},\qquad
T_{r\ell}=\mathsf C_{C_r,B_\ell},\qquad r,\ell\in L_*.
\]
Ordering both rows and columns with the $B$ indices first and the
$C$ indices second, using increasing $\ell$ in each group, gives
\begin{equation}\label{eq:split}
\mathsf C[H,H]=\begin{pmatrix}G&T\\T&G\end{pmatrix},\qquad
\det\mathsf C[H,H]=\det E\det O,
\quad E=G+T,\quad O=G-T.
\end{equation}
Conjugation by $\begin{psmallmatrix}I&I\\I&-I\end{psmallmatrix}$
gives the diagonal blocks $E$ and $O$, proving the determinant
identity in \eqref{eq:split}.

The entries of $G$ and $T$ are coefficients of the following polynomials:
\begin{align}
P_\ell(t)&=\prod_{j=1}^{\ell}((d-j)t-j)
                  \prod_{j=1}^{m-\ell}((d-j)-jt),\notag\\
R_\ell(t)&=\prod_{j=1}^{\ell}(-j(1+t))
                  \prod_{j=1}^{m-\ell}((d-j)-jt),\label{eq:products}\\
G_{r\ell}&=[t^r]P_\ell(t),\qquad
T_{r\ell}=[t^r]R_\ell(t),\qquad r,\ell\in L_* .\notag
\end{align}
Indeed, $P_\ell(t)=\mathscr L_{B_\ell}(t,1,0)$ and
$R_\ell(t)=\mathscr L_{B_\ell}(0,1,t)$. Since
$\mathscr L_{B_\ell}$ is homogeneous of degree $m$, the respective
coefficients of $t^r$ are those of
$X_1^rX_2^{m-r}X_3^0$ and $X_1^0X_2^{m-r}X_3^r$,
which are precisely $G_{r\ell}$ and $T_{r\ell}$.

The two determinants can be evaluated entirely by integer arithmetic.
For an $11\times11$ integer matrix $A$, put $\Phi_A(\varnothing)=1$
and, for $J=\{j_1<\cdots<j_k\}\subseteq\{1,\ldots,11\}$, set
\begin{equation}\label{eq:integerrecurrence}
\Phi_A(J)=\sum_{q=1}^k(-1)^{k+q}A_{k,j_q}
                    \Phi_A(J\setminus\{j_q\}).
\end{equation}
Expansion along the last row gives
$\Phi_A(J)=\det A[\{1,\ldots,k\},J]$, so
$\det A=\Phi_A(\{1,\ldots,11\})$.
Applying \eqref{eq:integerrecurrence} to $E$ and $O$, with the entries
defined by \eqref{eq:products}, gives the strict bounds
\begin{equation}\label{eq:reducedsign}
\begin{aligned}
-131\cdot10^{566}&<\det E<-130\cdot10^{566},\\
495\cdot10^{567}&<\det O<496\cdot10^{567}.
\end{aligned}
\end{equation}
Hence $\det E<0<\det O$. Together with \eqref{eq:certificate}
and \eqref{eq:split}, this
proves Theorem~\ref{thm:interior}.

\paragraph{Boundary extensions.}

\begin{lemma}[Generalized Vandermonde positivity]\label{lem:gv}
If $0<z_1<\cdots<z_s$ and $0\leq t_1<\cdots<t_s$ are integers,
then $\det[z_i^{t_j}]_{i,j=1}^s>0$.
\end{lemma}
\begin{proof}
A nonzero polynomial with at most $s$ nonzero terms has at most
$s-1$ distinct positive zeros. This follows by induction: divide by
its lowest power, differentiate, and apply Rolle's theorem.
Consequently the displayed determinant never vanishes, since a
linear dependence of its columns would give such a polynomial with
$s$ positive zeros. Its sign is constant on the connected region of
strictly increasing positive nodes. To determine that sign, take
$z_i=\varepsilon^{s-i}$ with $0<\varepsilon<1$. The term for a
permutation $\pi$ has exponent $\sum_{i=1}^s(s-i)t_{\pi(i)}$.
Because $s-i$ strictly decreases and $t_i$ strictly increases,
the strict rearrangement inequality makes the identity permutation
the unique minimizer; its coefficient is $+1$.
The determinant is therefore positive for small
$\varepsilon$, and hence throughout the region.
\end{proof}

\begin{proposition}[Boundary factorization]\label{prop:boundary}
Let $\Omega\subseteq\I_d$, and let
$\Omega^\circ=\Omega\setminus\partial\I_d$. For each of the three
open edges, choose an orientation and let $T_e\subseteq\{1,\ldots,d-1\}$
be the selected grid parameters on that edge. Define
\[
A_d(T)=\left[
\binom dt\left(\frac rd\right)^t
                \left(\frac{d-r}{d}\right)^{d-t}
\right]_{r,t\in T},
\]
with both index lists increasing. Then
\begin{equation}\label{eq:boundaryfactor}
\det M_d[\Omega,\Omega]
=\left(\prod_{e=1}^3\det A_d(T_e)\right)
       \det M_d[\Omega^\circ,\Omega^\circ],
\qquad \det A_d(T_e)>0.
\end{equation}
Empty determinants are understood to be $1$.
\end{proposition}
\begin{proof}
Order rows and columns simultaneously by selected vertices, then
selected open-edge indices on each edge, and finally the strictly
interior indices. A vertex row is nonzero only at its own vertex
column, where the entry is $1$. An open-edge row vanishes at every
strictly interior column and at every column on another open edge.
The matrix is consequently block lower triangular, with vertex
singleton blocks $1$, the three blocks $A_d(T_e)$, and the interior
block on the diagonal. On the edge $\alpha_3=0$, write the row and
column indices as $(d-r,r,0)$ and $(d-t,t,0)$, respectively.
Substitution in \eqref{eq:M} gives the displayed entry of $A_d(T_e)$;
the other two edges follow by coordinate permutation.
This proves the factorization.

For $T=\{t_1<\cdots<t_s\}$ put $z_i=t_i/(d-t_i)$.
These nodes are strictly increasing and positive. For $r,t\in T$,
\[
(A_d(T))_{r,t}
=\left(\frac{d-r}{d}\right)^d\binom dt
  \left(\frac{r}{d-r}\right)^t,\qquad r,t\in T.
\]
Extracting the corresponding row and column factors yields
\begin{equation}\label{eq:edgepositive}
\det A_d(T)
=\left(\prod_{r\in T}\left(\frac{d-r}{d}\right)^d\right)
  \left(\prod_{t\in T}\binom dt\right)
  \det[z_i^{t_j}]_{i,j=1}^s>0
\end{equation}
by Lemma~\ref{lem:gv}. The case $T=\varnothing$ follows from the
empty-determinant convention.
\end{proof}

Apply Proposition~\ref{prop:boundary} with
$\Omega=\Lambda^\circ\cup S$. Its interior block is always the
same negative block from Theorem~\ref{thm:interior}, and every other
factor is positive. This proves \eqref{eq:any} and
Corollary~\ref{cor:any}.

\paragraph{The monomial-power consequence.}
For $X=\Lambda^\circ$, formula \eqref{eq:M} gives
\[
M_{41}[\Lambda^\circ,\Lambda^\circ]
=A_X\operatorname{diag}_{\beta\in X}
  \left(\frac{41!}{41^{41}\beta!}\right).
\]
By construction, $X$ consists of $758$ distinct vectors with positive
integer coordinates, so $X\subset[1,\infty)^3$.
All diagonal factors are strictly positive. Theorem~\ref{thm:interior}
therefore implies $\det A_X<0$, proving Corollary~\ref{cor:power}.

\end{document}